\documentclass[12pt,a4paper]{article}
\usepackage[margin=26mm,top=25mm,bottom=25mm,footskip=13mm]{geometry}
\usepackage{iftex}
\ifPDFTeX
 \usepackage[T1]{fontenc}
 \usepackage{lmodern}
\else
 \usepackage{fontspec}
\fi
\usepackage{amsmath,amssymb,amsthm,enumitem,tikz}
\usepackage[unicode]{hyperref}
\definecolor{accent}{HTML}{145963}
\hypersetup{colorlinks=true,linkcolor=accent,citecolor=accent,urlcolor=accent,
pdftitle={Minimum degree and connectivity of minimally 1-tough graphs}}
\setlist[enumerate]{leftmargin=2.9em,itemsep=3pt,topsep=5pt}
\newtheorem{theorem}{Theorem}
\newtheorem{lemma}[theorem]{Lemma}

\newcommand{\cC}{\mathcal C}

\newcommand{\step}[1]{\par\smallskip\noindent\textbf{#1}\enspace\ignorespaces}
\newcommand{\doi}[1]{\href{https://doi.org/#1}{doi:\allowbreak #1}}
\newcommand{\preprint}[1]{\href{https://arxiv.org/abs/#1}{arXiv:#1}}

\title{Minimum degree and connectivity of\\minimally $1$-tough graphs}

\author{Hui Ma,  Weihua Yang\thanks{Corresponding author. E-mail: ywh222@163.com; yangweihua@tyut.edu.cn}\\
	\\ \small Department of Mathematics, Taiyuan University of Technology,\\
	\small Taiyuan Shanxi-030024, China}
\date{}
\begin{document}
	\maketitle
	\small

\begin{abstract}
A graph $G$ is called minimally $1$-tough if $\tau(G)=1$ and
$\tau(G-e)<1$ for every $e\in E(G)$. Kriesell conjectured that every
minimally $1$-tough graph has minimum degree $2$. Recently, Luo and Wu
disproved this conjecture by constructing infinitely many minimally
$1$-tough graphs with minimum degree $3$ and connectivity $3$.
Hasanvand asked whether the minimum degree of a minimally $t$-tough
graph is bounded above by a constant depending only on $t$.
In this paper, we give a negative answer to this question for $t=1$.
We prove that for every integer $s\ge 2$, there exist infinitely many
minimally $1$-tough graphs $G$ with $\kappa(G)=\delta(G)=s$.


\end{abstract}

\section{Introduction}

Throughout this paper, all graphs are finite, undirected and simple.
Let $V(G)$ and $E(G)$ denote the vertex set and the edge set of a graph
$G$, respectively. For any $v\in V(G)$, let $N_G(v)$ denote the set of
neighbors of $v$ in $G$ and let $d_G(v)=|N_G(v)|$. For $A\subseteq V(G)$,
let $N_A(v)=N_G(v)\cap A$. We use $\delta(G)$, $\kappa(G)$ and $\omega(G)$
to denote the minimum degree, the connectivity and the number of
components of $G$, respectively. For $S\subseteq V(G)$, let $G[S]$ denote
the subgraph of $G$ induced by $S$ and let $G-S=G[V(G)\setminus S]$.

Chv\'atal~\cite{Chvatal} introduced the notion of toughness in 1973.
Let $t>0$. A graph $G$ is called \emph{$t$-tough} if
$|S|\ge t \omega(G-S)$ for every $S\subseteq V(G)$ with $\omega(G-S)\ge 2$.
The \emph{toughness} of a noncomplete graph $G$, denoted by $\tau(G)$,
is defined as
$$
  \tau(G)=\min\left\{\frac{|S|}{\omega(G-S)}:
       S\subseteq V(G),\ \omega(G-S)\ge 2\right\}.
$$
For a complete graph $G$, let $\tau(G)=+\infty$. A graph $G$ is called
\emph{minimally $t$-tough} if $\tau(G)=t$ and $\tau(G-e)<t$ for every
$e\in E(G)$.

It follows from the definition of toughness that
$\delta(G)\ge\kappa(G)\ge\lceil 2t\rceil$ for every noncomplete
$t$-tough graph $G$. Kriesell conjectured that every minimally
$1$-tough graph has minimum degree $2$ (see~\cite{KSV}).
Katona and Varga~\cite{KV} generalized this conjecture by proposing
that every minimally $t$-tough graph has minimum degree $\lceil 2t\rceil$.
Zheng and Sun~\cite{ZS} disproved the generalized conjecture by
constructing a family of $4$-regular minimally
$(1+\frac{1}{2j-1})$-tough graphs, where $j\ge 2$.

For $t=1$, Katona, Solt\'esz and Varga~\cite{KSV} proved that every
minimally $1$-tough graph of order $n$ has minimum degree at most
$n/3+1$ and that every minimally $1$-tough, claw-free graph is a cycle.
Recently, Luo and Wu~\cite{LW} disproved Kriesell's conjecture by
constructing infinitely many minimally $1$-tough graphs $G$ with
$\kappa(G)=\delta(G)=3$.

Hasanvand~\cite[Problem~4.2]{Hasanvand} asked whether, for each $t>0$,
there exists a positive integer $f(t)$ such that $\delta(G)\le f(t)$
for every minimally $t$-tough graph $G$. In this paper, we give a
negative answer to this question for $t=1$.

\begin{theorem}\label{main}
For every integer $s\ge 2$, there exist infinitely many pairwise
nonisomorphic minimally $1$-tough graphs $G$ such that
$$
                         \kappa(G)=\delta(G)=s.
$$
\end{theorem}

Hasanvand~\cite[Conjecture~4.1]{Hasanvand} also conjectured that for
every $c>0$, there exist $t>0$ and a minimally $t$-tough graph $G$ with
$\delta(G)/t\ge c$. By Theorem~\ref{main}, it suffices to take $t=1$
and $s\ge\max\{2,c\}$.

\section{Preliminaries}

By Katona and Varga~\cite[Proposition~2.2]{KV}, for every edge $e$
of a minimally $1$-tough graph $G$, there exists a set $S=S(e)$ such
that $e$ is a bridge of $G-S$ and
$$
                  \omega(G-S)=|S|,\qquad \omega((G-e)-S)=|S|+1.
$$
Indeed, $G$ is $2$-connected and deleting an edge increases the number
of components by at most $1$.

We use the following observation (see also~\cite[Section~4]{KSV}).
Let $F$ be a $1$-tough graph and let $e\in E(F)$. If there exists a
nonempty set $S=S(e)$ such that $\omega((F-e)-S)=|S|+1$, then every
$1$-tough spanning subgraph of $F$ contains $e$. Otherwise, for some
$1$-tough spanning subgraph $G$ of $F$, we have $e\notin E(G)$ and
$$
                \omega(G-S)\ge \omega((F-e)-S)=|S|+1\ge 2,
$$
a contradiction.

Let $T$ be a vertex set of a graph $F$ such that $F[T]$ is complete
and $F-T$ consists of $|T|\ge 2$ paths, each of order at least $2$.
For $\varnothing\ne U\subsetneq T$, let $\mathcal A_F(U)$ denote the
set of components $C$ of $F-T$ satisfying at least one of the following
two conditions.
\begin{enumerate}[label=\textup{(\roman*)}]
\item An endvertex of $C$ has a neighbor in $U$.
\item Two adjacent vertices of $C$ each have a neighbor in $U$.
\end{enumerate}
The following lemma is obtained by counting the components of $F-S$
as in Luo and Wu~\cite[Lemmas~3.1 and~3.5]{LW}.

\begin{lemma}\label{count}
Let $F$ and $T$ be as above. For any $\varnothing\ne U\subsetneq T$,
\begin{equation}\label{1}
 \max_{\substack{S\subseteq V(F)\\ T\setminus S=U}}
 \{\omega(F-S)-|S|\}=1+|U|-|\mathcal A_F(U)|.
\end{equation}
If every vertex of $F-T$ has a neighbor in $T$, then $\tau(F)=1$
if and only if
\begin{equation}\label{2}
 |\mathcal A_F(U)|\ge |U|+1
 \quad\text{for every }\varnothing\ne U\subsetneq T.
\end{equation}
\end{lemma}
\begin{proof}
Let $S\subseteq V(F)$ with $T\setminus S=U$. Since $F[T]$ is complete,
all vertices of $U$ are in the same component of $F-S$, say $C_0$.
For each component $C$ of $F-T$, at most $|S\cap V(C)|+1$ components
of $C-S$ are disjoint from $C_0$. If equality holds, then
$S\cap V(C)$ consists of pairwise nonadjacent internal vertices of $C$
and contains every vertex of $C$ having a neighbor in $U$. Hence, if
$C\in\mathcal A_F(U)$, at most $|S\cap V(C)|$ components of $C-S$
are disjoint from $C_0$. It follows that
$$
 \begin{aligned}
 \omega(F-S)&\le 1+|S\setminus T|+|T|-|\mathcal A_F(U)|\\
       &=|S|+1+|U|-|\mathcal A_F(U)|.
 \end{aligned}
$$
To show that equality can be attained, first delete $T\setminus U$.
For each component $C\notin\mathcal A_F(U)$ of $F-T$, delete all
vertices of $C$ having a neighbor in $U$. Let $S$ be the set of all
deleted vertices and let $C_0$ be the component of $F-S$ containing $U$. For each $C\notin\mathcal A_F(U)$, the vertices
of $S\cap V(C)$ are pairwise nonadjacent internal vertices of $C$.
Thus $C-S$ has exactly $|S\cap V(C)|+1$ components, each disjoint
from $C_0$. Every component in $\mathcal A_F(U)$ is contained in $C_0$.
This proves~\eqref{1}.

Now suppose that every vertex of $F-T$ has a neighbor in $T$.
If $T\subseteq S$, then $\omega(F-S)\le |T|+|S\setminus T|=|S|$.
If $S\cap T=\varnothing$, then $F-S$ is connected. In the remaining case $|S|\ge 1$.
Thus, by~\eqref{1}, $F$ is $1$-tough if and only if~\eqref{2} holds.
Since $\omega(F-T)=|T|$, we have $\tau(F)\le 1$.
\end{proof}

Let $e$ be an edge joining a vertex of $T$ to a vertex of $F-T$.
If $|\mathcal A_{F-e}(U)|=|U|$ for some $\varnothing\ne U\subsetneq T$,
then by~\eqref{1} applied to $F-e$, there exists a nonempty set
$S=S(e)$ such that $\omega((F-e)-S)=|S|+1$. Note that~\eqref{1} also holds
when some vertex of $F-T$ has no neighbor in $T$ in $F-e$.

\section{Construction of the graph}\label{cons}

Let $s\ge 3$ and let $k=s-1$. We first construct a graph $F$ and a
spanning subgraph $R$ of $F$. We will show that $F$ is $1$-tough and
that every $1$-tough spanning subgraph of $F$ contains $R$. Since
$\kappa(R)\ge k+1$ and $\delta(F)=k+1$, it will follow that every
such spanning subgraph has minimum degree and connectivity $k+1$.

Let $d=4k$ and let $m$ be a sufficiently large integer. Let $X$ and $Y$ be two disjoint sets with $|Y|=18dkm$
and $|X|=|Y|-2$. Let $T=X\cup Y$ and $q=2|X|$. Then $|T|=q+2$.
Let $F[T]$ be a complete graph. Following Luo and Wu~\cite{LW},
let $F-T$ consist of $q+2$ paths, two of which are denoted by
$Q_1$ and $Q_2$. Let $\cC$ denote the
set of the remaining $q$ paths.

In $R$, each internal vertex of a path $C\in\cC$ has exactly $k$
neighbors outside $C$. Additional edges are chosen so that $F$ is
$1$-tough and $\omega((F-e)-S(e))=|S(e)|+1$ for some nonempty set
$S(e)$ for every $e\in E(R)$. We first give the neighbors in $T$ of
the endvertices of the paths in $F-T$.

\step{The paths $Q_1$ and $Q_2$.}
Let $Q_1$ and $Q_2$ be two copies of $K_2$. Partition $Y$ into two
sets $Y_1$ and $Y_2$ of the same order. For $i=1,2$, let $u_i,v_i$
be the two endvertices of $Q_i$, and let
$N_T(u_i)=Y_1$ and $N_T(v_i)=Y_2$.

\step{The endvertices of the paths in $\cC$.}
Arrange the vertices of $X$ on a cycle. Starting from each vertex of
$X$, take $2k$ consecutive vertices in the clockwise direction and
choose two paths in $\cC$ for these vertices. Since $q=2|X|$, we can
choose the paths so that each path in $\cC$ is chosen exactly once.
On each of the two paths, join one endvertex to the first $k$ vertices
and the other endvertex to the last $k$ vertices. These are all the
edges joining the endvertices of the paths in $\cC$ to $T$.

For $x\in X$, let $D(x)$ denote the set of paths in $\cC$ having an
endvertex adjacent to $x$. Each vertex $x$ belongs to exactly $2k$
of the sets of consecutive vertices. Hence $|D(x)|=4k=d$.
For $Z\subseteq X$, let $D(Z)=\bigcup_{x\in Z}D(x)$.

\step{Claim 1.} For any nonempty subset $Z$ of $X$,
\begin{equation}\label{3}
                         |D(Z)|\ge |Z|+d-1.
\end{equation}
\begin{proof}
If every set of $2k$ consecutive vertices contains a vertex of $Z$,
then $|D(Z)|=2|X|\ge |Z|+d-1$. Otherwise, there exists a vertex
$z\in Z$ such that the $2k$ vertices immediately preceding $z$ are
in $X\setminus Z$. Starting from any of the $2k-1$ vertices immediately
preceding $z$, the corresponding set of $2k$ consecutive vertices
contains $z$. Each vertex of $Z$ also gives two paths in $D(Z)$.
Thus
\[
                  |D(Z)|\ge 2(|Z|+2k-1)\ge |Z|+d-1.\qedhere
\]
\end{proof}

\step{Two auxiliary graphs on $Y$.}
For each internal vertex $v$ of a path in $\cC$, all its neighbors
in $T$ will belong to $Y$. For distinct vertices $y,y'\in Y$, we say
that the pair $\{y,y'\}$ occurs at an edge $uv$ of a path $C\in\cC$ if $u,v$ are internal vertices of $C$ and $yuvy'$ or $yvuy'$ is
a path of $F$. We also say that $\{y,y'\}$ occurs on $C$.
We use two graphs $J$ and $H$ on $Y$ to specify the paths in $\cC$
on which each pair occurs.

Partition $Y$ into nine sets $W_1,\ldots,W_9$ of the same order.
For each $1\le h\le 9$, partition $W_h$ into $2d$ sets
$A_{h,j}, B_{h,j}$, $1\le j\le d$, each of order $km$. Let
$$
                  J=\bigcup_{h=1}^9\bigcup_{j=1}^d
                      K_{A_{h,j},B_{h,j}},
$$
where $K_{A_{h,j},B_{h,j}}$ is the complete bipartite graph with
partite sets $A_{h,j}$ and $B_{h,j}$.

For every $x\in X$ and $C\in D(x)$, we choose a set
$L_{x,C}\subseteq W_1$ of order $d$. Since the two endvertices of each path in $\cC$ have
exactly $2k$ distinct neighbors in $X$, we need $2kq$ such sets.

\step{Claim 2.} The sets $L_{x,C}$ can be chosen so that each of them
contains exactly one vertex of each of $A_{1,1},\ldots,A_{1,d}$,
any two of them have at most one common vertex, and their union has
order at most $dr$, where $r=\lceil\sqrt{2kq\binom d2}\rceil$.
\begin{proof}
Since $q=36dkm-4$ and $k,d$ are fixed, $r\le km$ for sufficiently
large $m$. Choose $r$ vertices from each of $A_{1,1},\ldots,A_{1,d}$
and consider the complete $d$-partite graph with these $d$ sets of
$r$ vertices as its partite sets. Let $\mathcal K$ be a maximal family
of pairwise edge-disjoint copies of $K_d$ in this graph.

There are $r^d$ copies of $K_d$, and each edge belongs to $r^{d-2}$
copies. By the maximality of $\mathcal K$, every copy of $K_d$ has a
common edge with some member of $\mathcal K$. Hence
$$
                 r^d\le |\mathcal K|\binom d2 r^{d-2},
       \qquad    |\mathcal K|\ge 2kq.
$$
Take the vertex sets of any $2kq$ members of $\mathcal K$ as the sets
$L_{x,C}$. Since the members of $\mathcal K$ are edge-disjoint, any
two of these sets have at most one common vertex.
\end{proof}

Let $H$ be the graph on $Y$ obtained by joining every two distinct
vertices of each $L_{x,C}$. By Claim~2, every edge of $H$ belongs to
exactly one of the complete graphs $H[L_{x,C}]$. Let $Z_0$ be the
set of nonisolated vertices of $H$. Then $|Z_0|\le dr$.

\step{Claim 3.} Every complete subgraph of $J\cup H$ of order at least
$3$ is a subgraph of $H$ and has order at most $d$.
\begin{proof}
For any $v\in B_{h,j}$, we have $N_{J\cup H}(v)=A_{h,j}$.
By Claim~2, $A_{h,j}$ is an independent set in $J\cup H$. Hence no
edge of $J$ is contained in a triangle of $J\cup H$. The claim follows
since $H$ is $d$-partite.
\end{proof}

We require that any two adjacent internal vertices of a path in $\cC$ have no common neighbor in $Y$. Furthermore, for any two distinct
vertices $y,y'\in Y$, we require the following.
\begin{enumerate}[label=\textup{(\roman*)},ref=\roman*]
\item\label{once} If $yy'\in E(J)$, then $\{y,y'\}$ occurs at exactly
one edge among all the paths in $\cC$.
\item\label{some} If $y,y'\in L_{x,C}$, then $\{y,y'\}$ occurs on
every path in $D(x)\setminus\{C\}$ and on no other path in $\cC$.
\item\label{all} If $yy'\notin E(J)\cup E(H)$, then $\{y,y'\}$ occurs
on every path in $\cC$.
\end{enumerate}
We first construct the paths and the edges required in~\textup{(\ref{once})}.
We then add edges to satisfy~\textup{(\ref{some})} and~\textup{(\ref{all})}.

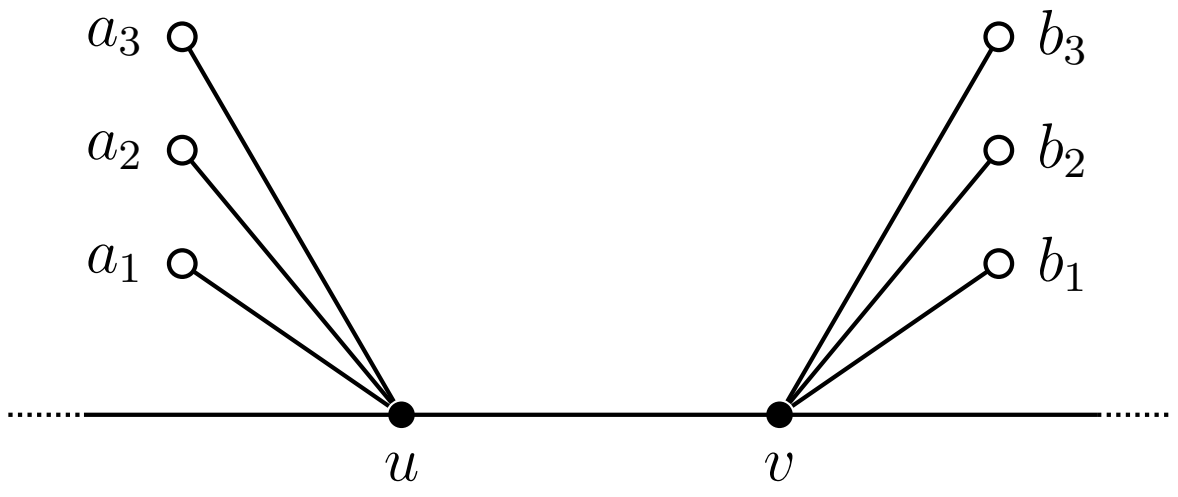
\begin{figure}[ht]
\centering
\begin{tikzpicture}[x=1cm,y=1cm,thick,
    nodev/.style={circle,draw=black,fill=white,inner sep=0pt,minimum size=5pt},
    pathv/.style={circle,fill=black,inner sep=0pt,minimum size=5pt}]
\draw (-3.35,0)--(3.35,0);
\draw[densely dotted] (-3.85,0)--(-3.35,0) (3.35,0)--(3.85,0);
\node[pathv,label=below:$u$] (v) at (-1.25,0) {};
\node[pathv,label=below:$v$] (w) at (1.25,0) {};
\foreach \i/\y in {1/1.0,2/1.75,3/2.5}{

 \draw (v)--(-2.7,\y) (w)--(2.7,\y);
 \node[nodev,label=left:$a_{\i}$] at (-2.7,\y) {};
 \node[nodev,label=right:$b_{\i}$] at (2.7,\y) {};
}
\end{tikzpicture}
\caption{The sets $B(u)$ and $B(v)$ for $k=3$. Each pair $\{a_i,b_j\}$ occurs at $uv$.}
\label{fig}
\end{figure}

\step{The internal vertices of the paths in $\cC$.}
For each component $K_{A_{h,j},B_{h,j}}$ of $J$, partition each of
$A_{h,j}$ and $B_{h,j}$ into $m$ sets of order $k$. Consider the
complete bipartite graph $K_{m,m}$ whose two partite sets consist of
the $m$ subsets of $A_{h,j}$ and the $m$ subsets of $B_{h,j}$,
respectively. For each edge of this $K_{m,m}$ joining two sets
$A\subseteq A_{h,j}$ and $B\subseteq B_{h,j}$, take two new vertices
$u,v$ and join $u$ to $v$, $u$ to every vertex of $A$, and $v$ to
every vertex of $B$. We will use $uv$ as an edge of a path in $\cC$
in the order $u,v$. Let $B(u)=A$ and $B(v)=B$ (see Figure~\ref{fig}).

Each pair $\{y,y'\}$ with $y\in A$ and $y'\in B$ occurs at $uv$.
Since every edge of $K_{m,m}$ is used exactly once, each pair corresponding to an edge of $J$ occurs at exactly
one of the new edges $uv$.
Moreover, each $y\in Y$ belongs to $B(v)$ for exactly $m$ of the new
vertices $v$.

By Hall's theorem, the edge set of each $K_{m,m}$ can be partitioned
into $m$ perfect matchings. In fact, after deleting the edges of a
perfect matching, the remaining graph is still regular and bipartite.
Number the perfect matchings in each $K_{m,m}$ from $1$ to $m$.

Fix $i$ with $1\le i\le m$. For each $h$, the $i$th perfect matchings
of the $d$ graphs corresponding to $W_h$ give $dm$ edges $uv$.
Take one such edge $u_hv_h$ for each $h$, $1\le h\le 9$, and join
$v_h$ to $u_{h+1}$ for $1\le h\le 8$. In this way we obtain a path
\begin{equation}\label{4}
                  u_1v_1u_2v_2\cdots u_9v_9.
\end{equation}
Repeating this procedure, we obtain $dm$ vertex-disjoint paths of
order $18$ for each $i$. For a fixed $i$, every vertex of $Y$ has
exactly one neighbor on the union of these $dm$ paths, since the
$i$th matching in each $K_{m,m}$ is a perfect matching.

Whenever we join two paths of the form~\eqref{4}, we join the last
vertex of the first path to the first vertex of the second path.
For each $i=1,\ldots,k+1$, join the $dm$ paths corresponding to $i$
to form a path $D_i$. Thus $D_1,\ldots,D_{k+1}$ are vertex-disjoint
and every vertex of $Y$ has a neighbor on each $D_i$.
Join these $k+1$ paths in this order and use the resulting path as a
subpath of a path in $\cC$.

Distribute the remaining $dm(m-k-1)$ paths of order $18$ among the
$q$ paths in $\cC$ so that the numbers assigned to any two of them
differ by at most $1$. For each $C\in\cC$, join the paths assigned
to $C$ in the above manner, keeping $D_1,\ldots,D_{k+1}$ as subpaths.
Finally, join the first and last vertices of the resulting path to
the two endvertices chosen earlier. Since $q=36dkm-4$, each path in $\cC$ contains at least
\begin{equation}\label{5}
 \left\lfloor\frac{dm(m-k-1)}q\right\rfloor
       \ge \frac{m-k-1}{36k}-1
\end{equation}
paths of the form~\eqref{4} disjoint from $D_1,\ldots,D_{k+1}$.

Let $R$ consist of the paths, the edges joining their endvertices to
$T$ and the edges $vy$ with $v$ internal and $y\in B(v)$.

For two consecutive vertices $v_h,u_{h+1}$ in~\eqref{4},
their neighbors in $Y$ belong to different sets $W_h,W_{h+1}$.
The same holds for the last vertex of one path of order $18$ and
the first vertex of the next, since their neighbors belong to $W_9$
and $W_1$, respectively. Hence adjacent internal vertices have no
common neighbor in $Y$. Also, \textup{(\ref{once})} holds and no pair
corresponding to an edge of $H$ occurs on any path in $\cC$ so far.

\step{The remaining edges of $F$.}
For each $C\in\cC$, let $H_C$ be the graph on $Y$ whose edges are
the pairs required on $C$ by \textup{(\ref{some})} and
\textup{(\ref{all})}. More precisely,
\begin{equation}\label{6}
 E(H_C)=E\bigl(\overline{J\cup H}\bigr)\ \cup
 \bigcup_{\substack{x\in X,\ C\in D(x)\\ C'\in D(x)\setminus\{C\}}}
                    E(H[L_{x,C'}]).
\end{equation}

\step{Claim 4.} For each $C\in\cC$, the edges of $H_C$ can be covered
by at most $\lfloor dm(m-k-1)/q\rfloor$ complete bipartite subgraphs
of $H_C$ such that each partite set of each subgraph is contained
in some $W_h$.
\begin{proof}
We first consider the edges of $\overline{J\cup H}$. Each of the
$18d$ sets $A_{h,j},B_{h,j}$ induces a complete graph of order $km$
in $\overline{J\cup H}$.

We show by induction on $a$ that the edges of a complete graph of
order at most $2^a$ can be covered by at most $a$ complete bipartite
subgraphs. This is clear for $a=0$. Let $a\ge 1$. Partition the
vertices into two sets of order at most $2^{a-1}$. The edges between
the two sets form a complete bipartite graph. By induction, the edges
in each set can be covered by at most $a-1$ complete bipartite graphs.
For each $i$ from $1$ to $a-1$, take the union of the first partite
sets of the two $i$th graphs and the union of their second partite
sets, using empty sets if necessary. All edges between
these two unions are present. Thus $a-1$ further complete bipartite
graphs suffice. It follows that at most $18d\lceil\log_2(km)\rceil$
complete bipartite graphs are needed for the edges within the $18d$ sets.

Let $A,B$ be two distinct sets among these $18d$ sets. If $A$ and
$B$ are the partite sets of a component of $J$, then no edge of
$\overline{J\cup H}$ joins $A$ and $B$. Otherwise, all vertices of
$A\setminus Z_0$ are adjacent to all vertices of $B$ in
$\overline{J\cup H}$. For each $z\in A\cap Z_0$, take the star with
center $z$ and endvertices in $B\setminus N_H(z)$, provided this set
is nonempty. Hence at most $1+dr$ complete bipartite graphs suffice
for the edges between $A$ and $B$.

For the second term of~\eqref{6}, there are $2k$ choices for $x$
and $d-1$ choices for $C'$ for each $x$. Each edge itself is a
complete bipartite graph. Thus the total number of complete bipartite
graphs needed is at most
$$
 18d\lceil\log_2(km)\rceil+
 \binom{18d}{2}(1+dr)+2k(d-1)\binom d2 .
$$
Since $r=\lceil\sqrt{2kq\binom d2}\rceil$ and $q=36dkm-4$, the ratio
of this number to $m$ tends to $0$ as $m$ tends to infinity.
The claim follows from~\eqref{5}.
\end{proof}

For each $C\in\cC$, choose a family of complete bipartite graphs as
in Claim~4. By~\eqref{5}, for each of these graphs we can choose a
different subpath of $C$ of the form~\eqref{4} disjoint from
$D_1,\ldots,D_{k+1}$, using the subpaths in the preceding construction.

Let $A,B$ be the partite sets of one such graph. Since $A\cup B$
is contained in the union of at most two of $W_1,\ldots,W_9$,
there exists an $h\in\{2,5,8\}$ such that
$$
                (A\cup B)\cap(W_{h-1}\cup W_h\cup W_{h+1})
                     =\varnothing.
$$
On the subpath chosen for this graph, join $u_h$ to every vertex
of $A$ and $v_h$ to every vertex of $B$. Repeat this for each of
the complete bipartite graphs on each path in $\cC$. This completes
the construction of $F$.

\step{Claim 5.} In $F$, any two adjacent internal vertices of a path in $\cC$ have no common neighbor in $Y$, and
\textup{(\ref{once})}--\textup{(\ref{all})} hold.
\begin{proof}
Let $u,v$ be two adjacent internal vertices of a path $C\in\cC$.
Let $y\in N_Y(u)$ and $y'\in N_Y(v)$. If both $uy$ and $vy'$ are
in $R$, then $y\ne y'$ by the construction of $R$.

Suppose that exactly one of $uy$ and $vy'$ is in $E(F)\setminus E(R)$.
By symmetry, we may assume that $uy$ is the new edge. Then $u$ is
either $u_h$ or $v_h$ for some $h\in\{2,5,8\}$ in~\eqref{4}. Hence
$y'\in W_{h-1}\cup W_h\cup W_{h+1}$, while $y$ does not belong to
this union. Thus $y\ne y'$ and $yy'\notin E(J)\cup E(H)$.

Suppose that both $uy$ and $vy'$ are in $E(F)\setminus E(R)$.
Since $h\in\{2,5,8\}$ and only one edge $u_hv_h$ was chosen on each
of the disjoint subpaths of order $18$, we have $uv=u_hv_h$ for
one of these edges. Thus $y$ and $y'$ are in different partite sets
of the same complete bipartite subgraph of $H_C$. Hence $y\ne y'$
and $yy'\in E(H_C)$.

It follows that $N_Y(u)\cap N_Y(v)=\varnothing$ and that no pair corresponding to an edge of
$J$ occurs at any other edge. Consequently \textup{(\ref{once})} holds.
By Claim~4, every pair corresponding to an edge of $H_C$ occurs on
$C$. Moreover, if $yy'\in E(H)$ and $\{y,y'\}$ occurs on $C$, then
$yy'\in E(H_C)$. Since each edge of $H$ belongs to exactly one of the complete
graphs $H[L_{x,C'}]$, \textup{(\ref{some})} and \textup{(\ref{all})}
follow from~\eqref{6}.
\end{proof}

\section{Proof of Theorem~\ref{main}}

Let $F$ and $R$ be the graphs constructed in Section~\ref{cons}.
For $W\subseteq Y$, let $\mathcal B(W)$ be the set of paths in $\cC$
on which some pair of vertices of $W$ occurs.
Clearly, $\mathcal B(W)=\varnothing$ if $|W|\le 1$.

\begin{lemma}\label{tough}
$\tau(F)=1$.
\end{lemma}
\begin{proof}
We first show that
\begin{equation}\label{7}
 |\mathcal B(W)|\ge
 \begin{cases}
   1,& |W|=2,\\
   d-1,& 3\le |W|\le d,\\
   q,& |W|>d.
 \end{cases}
\end{equation}
By Claim~5, each pair occurs on at least one path in $\cC$.
Let $|W|\ge 3$. If two vertices of $W$ are nonadjacent in $J\cup H$,
then $\mathcal B(W)=\cC$ by \textup{(\ref{all})}. Otherwise, $W$
induces a complete graph in $J\cup H$. By Claim~3, $|W|\le d$ and
any two vertices of $W$ are adjacent in $H$. By \textup{(\ref{some})},
each such pair occurs on $d-1$ paths in $\cC$. This proves~\eqref{7}.

Let $\varnothing\ne U\subsetneq T$, $Z=U\cap X$ and $W=U\cap Y$.
A path in $\cC$ has an endvertex adjacent to some vertex of $U$
if and only if it belongs to $D(Z)$. By Claim~5, two adjacent
internal vertices of a path in $\cC$ have no common neighbor in $Y$.
Thus $\mathcal A_F(U)\cap\cC=D(Z)\cup\mathcal B(W)$. Also, $Q_1,Q_2\in\mathcal A_F(U)$ if
and only if $W\ne\varnothing$.

\step{Case 1.} $W=\varnothing$ or $|W|>d$.

If $W=\varnothing$, then $Z=U$ and by~\eqref{3},
$|\mathcal A_F(U)|=|D(Z)|\ge |U|+d-1\ge |U|+1$.
If $|W|>d$, then by~\eqref{7},
$|\mathcal A_F(U)|=q+2=|T|\ge |U|+1$.

\step{Case 2.} $1\le |W|\le d$.

If $Z\ne\varnothing$, then by~\eqref{3},
$$
 |\mathcal A_F(U)|\ge |D(Z)|+2\ge |Z|+d+1\ge |U|+1.
$$
If $Z=\varnothing$, then $W=U$. Since $|\mathcal B(W)|\ge |W|-1$
by~\eqref{7} for $|W|\ge 2$, and $\mathcal B(W)=\varnothing$ for
$|W|=1$, we have
$$
        |\mathcal A_F(U)|=|\mathcal B(W)|+2\ge |U|+1.
$$
As every vertex of $F-T$ has a neighbor in $T$, the result follows
from Lemma~\ref{count}.
\end{proof}

\begin{lemma}\label{edges}
Every $1$-tough spanning subgraph of $F$ contains $R$.
\end{lemma}
\begin{proof}
Let $e\in E(R)$. We show that there exists a nonempty set $S=S(e)$
such that $\omega((F-e)-S)=|S|+1$. If $e\in E(F-T)$, let $S=T$.
Since each component of $F-T$ is a path,
$\omega((F-e)-T)=|T|+1$.

Now let $e$ be an edge joining $T$ to $F-T$. By~\eqref{1}, it
suffices to find a set $\varnothing\ne U\subsetneq T$ such that
$|\mathcal A_{F-e}(U)|=|U|$. We choose $U$ as in Luo and
Wu~\cite[Proposition~3.6]{LW}.

\step{Case 1.} $e=xv$, where $x\in X$ and $v$ is an endvertex of
a path $C\in\cC$.

Let $U=\{x\}\cup L_{x,C}$. In $F-e$, the paths in $\cC$ having
an endvertex adjacent to $x$ are precisely those in $D(x)\setminus\{C\}$.
By \textup{(\ref{some})}, each pair of vertices of $L_{x,C}$ occurs on
all these paths and on no other path in $\cC$. By Claim~5, no vertex
of $L_{x,C}$ is adjacent to two consecutive internal vertices.
Both $Q_1$ and $Q_2$ have an endvertex adjacent to a vertex of
$L_{x,C}$. Hence
$$
             |\mathcal A_{F-e}(U)|=d-1+2=d+1=|U|.
$$

\step{Case 2.} $e=uy$, where $u$ is an internal vertex of a path in $\cC$ and $y\in B(u)$.

By the construction of $R$, there exists an internal vertex $v$
adjacent to $u$ such that $B(u)$ and $B(v)$ are contained in different
partite sets of the same component of $J$. Let $y'\in B(v)$ and
$U=\{y,y'\}$. Then $yy'\in E(J)$. By \textup{(\ref{once})}, $uv$
is the only edge at which $\{y,y'\}$ occurs. Since
$N_Y(u)\cap N_Y(v)=\varnothing$, we have $uy',vy\notin E(F)$.
Thus, in $F-e$, the pair $\{y,y'\}$ does not occur on any path in $\cC$. By Claim~5, neither $y$ nor $y'$ is adjacent to two consecutive
internal vertices. Hence $\mathcal A_{F-e}(U)=\{Q_1,Q_2\}$ and
$|\mathcal A_{F-e}(U)|=2=|U|$.

\step{Case 3.} $e=vy$, where $v$ is an endvertex of $Q_i$ and $y\in Y$.

Let $U=\{y\}$. Since $y$ has exactly one neighbor on each of
$Q_1$ and $Q_2$, it has no neighbor on $Q_i$ in $F-e$.
By Claim~5, $\mathcal A_{F-e}(U)=\{Q_{3-i}\}$.
Thus $|\mathcal A_{F-e}(U)|=1=|U|$.

In each case the required set $S(e)$ exists. By the observation in
Section~2, every $1$-tough spanning subgraph of $F$ contains $e$.
\end{proof}

\begin{lemma}\label{conn}
$\kappa(R)\ge k+1$.
\end{lemma}
\begin{proof}
Let $S\subseteq V(R)$ with $|S|\le k$. Since $D_1,\ldots,D_{k+1}$
are vertex-disjoint, there exists an $i$ such that $V(D_i)\cap S$
is empty. Let $C_0$ be the component of $R-S$ containing $D_i$.
By the construction of $R$, every vertex of $Y$ has a neighbor on
$D_i$. Hence $Y\setminus S\subseteq V(C_0)$.

Let $u\notin S$ be an internal vertex of a path in $\cC$.
If $B(u)\setminus S\ne\varnothing$, then $u\in V(C_0)$.
Otherwise, since $|B(u)|=k$ and $|S|\le k$, we have $S=B(u)\subseteq Y$.
Let $v$ be an internal vertex adjacent to $u$ on the same path.
Then $v\notin S$ and $B(v)\cap S=B(v)\cap B(u)=\varnothing$.
Thus $v\in V(C_0)$, which implies that $u\in V(C_0)$.

For any $x\in X\setminus S$, we have $|D(x)|=d>k$.
Since the paths in $D(x)$ are vertex-disjoint, there exists a path
$C\in D(x)$ with $V(C)\cap S=\varnothing$. As each internal vertex
of $C$ is in $C_0$ and $x$ is adjacent to an endvertex of $C$, we
have $x\in V(C_0)$.

Let $u\notin S$ be an endvertex of a path in $\cC$. If $u$ has
a neighbor in $X\setminus S$, then $u\in V(C_0)$. Otherwise, since
$|N_X(u)|=k$, we have $S=N_X(u)\subseteq X$. Thus the internal vertex
adjacent to $u$ on this path is in $C_0$, and hence $u\in V(C_0)$.
Finally, each endvertex of $Q_1$ or $Q_2$ has more than $k$ neighbors
in $Y$. It follows that every vertex of $R-S$ is in $C_0$.
Therefore $R-S$ is connected.
\end{proof}

\begin{proof}[Proof of Theorem~\ref{main}]
If $s=2$, then every cycle of order at least $4$ is a minimally
$1$-tough graph with minimum degree and connectivity $2$.

Let $s\ge 3$ and $k=s-1$. By Lemma~\ref{tough}, $F$ is $1$-tough.
Let $G$ be a $1$-tough spanning subgraph of $F$ with the minimum
number of edges. By Lemma~\ref{edges}, $R\subseteq G\subseteq F$.
Since $R-T=F-T$, we have $\omega(G-T)=|T|$. Thus $\tau(G)=1$.
By the choice of $G$, $\tau(G-e)<1$ for every $e\in E(G)$.
Therefore $G$ is minimally $1$-tough.

Let $u$ be an endvertex of a path in $\cC$. By Lemma~\ref{conn},
$$
 k+1\le\kappa(R)\le\kappa(G)\le\delta(G)\le d_F(u)=k+1.
$$
Hence $\kappa(G)=\delta(G)=s$.

There are $q+2$ vertices in $T$ and $2q+4$ endvertices of the paths.
Each of the $9d$ components of $J$ gives $m^2$ pairs of internal
vertices. Hence
$$
              |V(G)|=3q+6+18dm^2,\qquad q=36dkm-4.
$$
Since $m$ can be arbitrarily large, the result follows.
\end{proof}

Note that every $1$-tough spanning subgraph of $F$ has minimum degree
and connectivity $s$. The neighborhood of any endvertex of a path in $\cC$ is a minimum vertex cut in every such spanning subgraph.
On the other hand, each vertex of $Y$ has degree at least $m+2$ in $R$.
It would be interesting to know whether there exists a constant $c$
such that for every integer $s\ge 2$ there exists a minimally
$1$-tough graph $G$ with $\delta(G)\ge s$ and
$\Delta(G)\le c\delta(G)$, where $\Delta(G)$ denotes the maximum
degree of $G$.

\section*{Artificial Intelligence Use Declaration}
ChatGPT (OpenAI) was used to develop the construction and  the proofs, as well as in drafting the manuscript. The authors  take full responsibility
for the content of this paper.

\end{document}